\documentclass[notitlepage,11pt,draft]{article}
\usepackage{amssymb,amsfonts,amsmath,geometry,esint,enumitem,comment}

\usepackage[normalem]{ulem}

\usepackage{color,geometry}

\catcode`\@=11
\@addtoreset{equation}{section}

\catcode`\@=12

\allowdisplaybreaks

\def\proof{\noindent{\textbf{Proof. }}}
\def\QED{\hfill {$\square$}\goodbreak \medskip}

\newtheorem{Theorem}{Theorem}[section]
\newtheorem{Lemma}[Theorem]{Lemma}
\newtheorem{Proposition}[Theorem]{Proposition}
\newtheorem{Corollary}[Theorem]{Corollary}
\newtheorem{Remark}[Theorem]{Remark}

\def\R{\mathbb{R}}

\def\N{\mathbb{N}}

\def\f{\varphi}
\def\eps{\varepsilon}
\def\S{\mathbb S}

\begin{document}

\title{\Large{Linear biharmonic Dirichlet problems on perturbed cones\\ involving the Rellich potential}}

\author{Paolo Caldiroli\footnote{Dipartimento di Matematica ``Giuseppe Peano'', Universit\`a degli Studi di Torino, via Carlo Alberto 10, 10123 Torino, Italy. Email: {paolo.caldiroli@unito.it}} ,~
 Roberta Musina\footnote{Dipartimento di Scienze Matematiche, Informatiche e Fisiche, Universit\`a di Udine,
via delle Scienze 206, 33100 Udine, Italy. Email: {roberta.musina@uniud.it}}}

\date{}

\maketitle

\begin{abstract}
{We study linear variational problems on perturbed cones in $\R^d$, with Dirichlet boundary conditions, ruled by the biharmonic operator, and involving the Rellich potential $|x|^{-4}$. In particular, we 
prove some existence results in case of bulging cones, i.e., domains strictly containing a cone $\mathcal C$, and coinciding with $\mathcal C$ in a neighborhood of 0 and at infinity. Among the cases we consider, perturbed half-spaces deserve a particular interest.
{\small }}

\vskip0.5cm

\noindent
\textbf{Keywords:} {Biharmonic operator; Rellich inequalities; singular potentials; boundary singularities; unbounded domains; variational methods; concentration-compactness.}

\medskip\noindent
\textbf{2020 Mathematics Subject Classification:} 35J30, 35J35, 35J40, 35J75.
\end{abstract}

\section{Introduction}

This work stems from Rellich's inequality
\[
R_d\int_{\R^d}\left|x\right|^{-4}u^2\,dx\le\int_{\R^d}\left(\Delta u\right)^2dx
\quad\forall u\in C^\infty_c(\R^d\setminus\{0\}),
\]
proved by Rellich in 1953 (see \cite{R1956}), with optimal constant
\[
R_d=\begin{cases}\gamma_d^2&\text{if $d\ne 2$},\\0&\text{if $d=2$},\end{cases}
\qquad\text{where}\qquad
\gamma_d=\frac{d(d-4)}4.
\]
This inequality has been the subject of intense study (see \cite{BEL2015, B1989, BC2025, CM2012, CM2026, M2000, Y1999} and references therein, to cite a necessarily incomplete bibliographical list).

In dimension $d=2$ and $d=4$ the Rellich constant on $\R^d\setminus\{0\}$ vanishes because of 
a resonance phenomenon, described in \cite{CM2012}. This fact is better understood if we 
consider more general unbounded domains $\Omega \subseteq \R^d\setminus\{0\}$ and analyze the main features
of the minimization problem
\begin{equation*}\label{mu0(Omega)}
\inf_{\scriptstyle u\in D^2_0(\Omega)\atop\scriptstyle u\ne 0}J_0(u)=:\mu_0(\Omega)\,,\qquad J_0(u):=\frac{\displaystyle\int_{\Omega}\left(\Delta u\right)^2dx}{\displaystyle\int_{\Omega}\left|x\right|^{-4}u^2\,dx}\,,
\end{equation*}
defined on the homogeneous Sobolev space
\[
D^2_0(\Omega):=\text{the completion of $C^\infty_c(\Omega)$ with respect to the norm }\|u\|^2=\big\|\Delta u\big\|^2_{L^2}+\big\||x|^{-2}u\big\|^2_{L^2}\,.
\]
First, let $\Omega=\mathcal C$ be a cone, namely, a dilation invariant domain of the form
\[
\mathcal C=\left\{x\in\R^d\setminus\{0\}~:~\frac x{\left|x\right|}\in\omega\right\}\quad\text{with $\omega \subseteq\S^{d-1}$}\,.
\]
As discussed in \cite{CM2012}, the minimization problem
\begin{equation}\label{pb-0-cone}
\mu_0(\mathcal C)=\inf_{\scriptstyle u\in D^2_0(\mathcal C)\atop\scriptstyle u\ne 0}J_0(u)\,,\qquad 
\end{equation}
is related to 
\begin{equation}\label{md(omega)}
m_d(\omega):=
\inf_{\scriptstyle \varphi\in H^2_0(\omega)\atop\scriptstyle \varphi\ne 0}\frac{\displaystyle\int_{\omega}\left(\Delta_\sigma\varphi-\gamma_d\varphi \right)^2d\sigma}{\displaystyle\int_{\omega}\varphi^2\,d\sigma}\,,
\end{equation}
where $\Delta_\sigma$ denotes the Laplace--Beltrami operator on the unit sphere. 
In \cite{CM2012}, we proved that
\begin{equation}\label{m(omega)=mu(C)}
\mu_0(\mathcal C)=m_d(\omega)\,.
\end{equation}
Since $m_d(\omega)$ is achieved by the Rellich Theorem, 
from \eqref{m(omega)=mu(C)} we first inferred that $\mu_0(\mathcal C)>0$ unless $-\gamma_d$ is
an eigenvalue of $-\Delta_\sigma$ on $H^2_0(\omega)$; the latter can occur only if $\omega=\S^3$, i.e., $\mathcal C=\R^4\setminus\{0\}$, or $\omega=\S^1$, i.e., $\mathcal C=\R^2\setminus\{0\}$.
Moreover, we showed that the infimum $\mu_0(\mathcal C)$ is never attained in
$D^2_0(\mathcal C)$ (see also Remark \ref{R:Roberta}). 

In the present paper we push further this study by considering a 
broader class of minimization problems that include \eqref{pb-0-cone} and incorporate several additional features.
In particular, we are interested in understanding how perturbations of the domain and of the functional $J_0$ affect the existence or nonexistence of minimizers. Our main result concerns the case of domains in $\R^d$, $d\ge 2$, of the form
\begin{equation}\label{eq:Omega=cone+}
\Omega=\mathcal C\cup\Omega_0\quad\text{with $\mathcal C$ a cone, $\Omega\ne\mathcal C,~\Omega_0$ bounded and $\mathrm{dist}(0,\Omega_0)>0$.}
\end{equation}
A domain like \eqref{eq:Omega=cone+} will be called a \emph{bulging cone} with  underlying cone $\mathcal C$. 
Following \cite{BM1997, FM2012}, we can also introduce a weight-free $L^2$ term, and study also the problems
\begin{equation}\label{mu-lambda(Omega)}
\inf_{\scriptstyle u\in D^2_0(\Omega)\cap L^2(\Omega)\atop\scriptstyle u\ne 0}J_\lambda(u)=:\mu_\lambda(\Omega)\,,\qquad J_\lambda(u):=\frac{\displaystyle\int_{\Omega}\left(\Delta u\right)^2dx-\lambda\int_\Omega u^2\,dx}{\displaystyle\int_{\Omega}\left|x\right|^{-4}u^2\,dx}\,,
\end{equation}
where $\lambda\ne 0$ is a real parameter. Since $\mathcal C\cap B_\eps=\Omega\cap B_\eps$ for $\eps>0$ small enough, by \cite{CM2026}, it holds that
\begin{equation}
\label{dis:large}
\mu_\lambda(\Omega)\le \mu_0(\mathcal C)\quad \forall \lambda\in\R\,.
\end{equation}
The main result of this work is the following.
\begin{Theorem}\label{cone+}
Let $\Omega$ be a domain in $\R^d$ as in \eqref{eq:Omega=cone+}. 
Then $\mu_\lambda(\Omega)=-\infty$ for every $\lambda>0$, and  
the function $\lambda \mapsto \mu_\lambda(\Omega)$ is non increasing, concave, and  continuous on 
$ \left(-\infty,0\right]$.

If, in addition, the underlying cone $\mathcal C$ is smooth (i.e. $\mathcal C\cap\S^{d-1}$ is smooth in $\S^{d-1}$), then, setting
\begin{equation}\label{lambda*}
\lambda_\Omega^*:=\inf\{\lambda\in\mathbb R~:~\mu_\lambda(\Omega)<\mu_0(\mathcal C)\}\,,
\end{equation}
we have that 
\begin{itemize}
\item[(i)]
$-\infty<\lambda_\Omega^*<0$;
\item[(ii)]
$\mu_\lambda(\Omega)$ is attained for any $\lambda\in\left(\lambda^*_\Omega,0\right]$;
\item[(iii)] 
The mapping $\lambda\mapsto \mu_\lambda(\Omega)$ is positive, strictly decreasing and strictly concave on $ \left[\lambda^*_\Omega,0\right]$;
\item[(iv)] 
$\mu_\lambda(\Omega)=\mu_0(\mathcal C)$ and is not attained for any $\lambda\in\left(-\infty,\lambda^*_\Omega\right)$.
\end{itemize}
\end{Theorem}
\noindent
In particular, it holds that $-\infty<\mu_\lambda(\Omega)<\mu_0(\mathcal C)$ if and only if $\lambda\in
\left(\lambda^*_\Omega,0\right]$. Further, we highlight the remarkable fact that the Rellich constant $\mu_0(\Omega)$ is attained in $D^2_0(\Omega)$, and that 
\begin{equation*}
\lambda^*_\Omega=\inf\left\{\lambda\in\R~:~\mu_\lambda(\Omega)\text{ is attained}\right\}.
\end{equation*}
Likely in \cite[proof of (1.7)]{BM1997}, the most challenging step in the proof of Theorem \ref{cone+} is the existence of some $\lambda<0$ such that $\mu_\lambda(\Omega)=\mu_0(\mathcal C)$. In \cite{CM2026}, the corresponding question for $\Omega$ bounded was left open. 

In Remark \ref{R:lambda*} we provide an estimate from below on the critical parameter $\lambda^*_\Omega$.
That estimate depends only on the distance of the bump from the singularity and neither on the size nor the geometry of the bump. We also point out that the regularity assumption on $\mathcal C$ enters only to show $(i)$.

The significance of Theorem \ref{cone+} becomes even clearer when compared with the case in which the domain  $\Omega$ is a cone or, more generally, is of the form
\begin{equation}\label{eq:Omega=cone-}
\Omega=\mathcal C\setminus K\quad\text{with $\mathcal C$ a cone, and $K$ compact, $0\not\in K$.}
\end{equation}
Indeed, for a domain as \eqref{eq:Omega=cone-} we have that
\begin{equation}\label{eq:mu-cone-}
\mu_\lambda(\mathcal C\setminus K)=\begin{cases}\mu_0(\mathcal C)&\text{ as $\lambda\le 0$}\\-\infty &\text{ as $\lambda>0$}\end{cases}
\end{equation}
and $\mu_\lambda(\Omega)$ is never achieved (see Corollary \ref{cone-}).

We see that the minimization problem \eqref{mu-lambda(Omega)} is highly sensitive to both the geometry of the domain and the contribution of the unweighted $L^2$-norm. 
This phenomenon can be interpreted within the framework of the concentration-compactness principle. In general, if a domain $\Omega$ coincides with a  cone $\mathcal C$ in neighborhoods of both the origin and infinity, 
a minimizing sequence for $\mu_\lambda(\Omega)$ may concentrate either at the origin or at infinity and,
upon rescaling,
asymptotically behave like a minimizing sequence for $\mu_0(\mathcal C)$. This phenomenon needs
$\mu_\lambda(\Omega)= \mu_0(\mathcal C)$. In this respect,  problem (\ref{pb-0-cone}) plays the role
of a problem ``at infinity", in the terminology of P.L. Lions.

For a bulging cone $\Omega$, the presence of the ``bump'' $\Omega\setminus\mathcal C$ rules out this loss of compactness. Its balancing effect between the origin and infinity prevents minimizing sequences from either concentrating near the origin or escaping to infinity, provided that $\lambda\le 0$ is close enough to $0$.

In contrast, for domains like \eqref{eq:Omega=cone-} and for $\lambda\le 0$, the missing portion $\mathcal C\setminus\Omega$ forces every minimizing sequence to concentrate either at the origin or at infinity. In this case, the additional $L^2$ term does not alter the limiting value, and one obtains that \(\mu_\lambda(\Omega)=\mu_0(\mathcal C)\).

These two cases illustrate the delicate interplay between the geometry of the domain, dilation invariance, and compactness. 

A further feature of the present linear setting is that minimizing sequences may exhibit dichotomy, with their mass splitting into {\it infinitely many components} (see Proposition \ref{L:severe-dichotomy}). This phenomenon is made possible by the linearity of the problem and cannot occur in the corresponding semilinear setting.

The paper is organized as follows. In Section \ref{S:cones}, we discuss some preliminary results for cones, or domains like \eqref{eq:Omega=cone-}. In particular, we state some variants of the Rellich inequality on cones which will be useful in the following. Moreover, we prove \eqref{eq:mu-cone-} for domains of the form \eqref{eq:Omega=cone-}.  In Section \ref{S:cone+} we establish some preliminary facts for  the minimization problem \eqref{mu-lambda(Omega)} when $\Omega$ is a bulging cone. Finally, in Section \ref{Proofs-Th-Omega}, we prove Theorem \ref{cone+}.  The most delicate step is to show that $\lambda^*_\Omega$ is finite. A similar issue was tackled for related lower order problems in \cite{BM1997, FM2012, F2012CCM, F2012NA} with a strategy that we cannot reproduce in our setting. Here we need some technical results, including a splitting lemma (Lemma \ref{L:splitting}) and a refined version of Rellich's inequality which involves local weighted integrals of the gradient (Lemma \ref{L:localgrad_R2}). As a by-product, we also obtain an improved version of global Rellich's inequality on cones (Corollary \ref{C:Roberta}).

We also quote the recent works \cite{CM2026, M2026}, where problems of the form \eqref{mu-lambda(Omega)} are considered on bounded domains with a singularity in the interior or on the boundary.
The Euler-Lagrange equations associated with the functional $J_0(\mathcal C)$, along with related issues, have been extensively investigated in the monograph \cite{KMR2001}.
For related problems concerning the Hardy inequality on cones and perturbed cones, see \cite{BFT2018} and \cite{PT2005}.

\subsection*{Notation}\label{Notation}

\begin{itemize}[leftmargin=*]
\item[$\bullet$] We denote by $B_r(x_0)$ the open Euclidean ball in $\R^d$ of radius $r>0$, centered at $x_0\in\R^d$. When $x_0=0$ we set $B_r=B_r(0)$. Moreover, $\{r_1<\left|x\right|<r_2\}$ denotes the open annulus of radii $0<r_1<r_2<\infty$. Similarly for $\{r_1\le\left|x\right|\le r_2\}$, etc.

\item
For a domain $\Omega$ in $\R^d$ 
we denote $D^2_0(\Omega):=$ the completion of $C^\infty_c(\Omega)$ with respect to the norm $\|u\|^2=\big\|\Delta u\big\|^2_{L^2}+\big\||x|^{-2}u\big\|^2_{L^2}$. Let us observe that $D^2_0(\Omega)$ is contained in $H^2_{loc}(\Omega)$.
Moreover, one has that $D^2_0(\Omega)\cap L^2(\Omega)=H^2_0(\Omega)$. 
\item
We denote by 
$\nabla_{\!\sigma}, \Delta_\sigma$ and $d\sigma$ the gradient, the Laplace-Beltrami operator, and the integration measure on the unit sphere $\S^{d-1}$,
respectively. 
\item $C$ denotes a generic positive constant, independent of the relevant quantities, whose value may change from line to line.
\end{itemize}

\section{Some variants of Rellich's inequalities on cones}\label{S:cones}

In the first part of this Section we discuss some variants of Rellich's inequalities on cones, involving also weighted integrals of the gradient.

\begin{Lemma}\label{L:localgrad_R1}
Let $\mathcal C$ be a cone in $\R^d$ and for $0\le r_1<r_2\le\infty$, let $\mathcal C_{r_1}^{r_2}=\mathcal C\cap\{r_1<|x|<r_2\}$. The following estimate holds for any $u\in D^2_0(\mathcal C)$:
\begin{equation}
\label{eq:R1}
\int_\mathcal C(\Delta u)^2\,dx\ge 
\int_\mathcal C|x|^{-4}(\Delta_\sigma u-\gamma_d u)^2\,dx
+\int_{\mathcal C_{r_1}^{r_2}}|x|^{-4}(\nabla u\cdot x)^2\,dx -\frac{(d-4)^2}2
\int_{\mathcal C_{r_1}^{r_2}}|x|^{-4}u^2\,dx\,.
\end{equation}
\end{Lemma}

\proof
We can assume that $u\in C^\infty_c(\mathcal C)$. Put $\omega=\mathcal C\cap \S^{d-1}$ and consider the operator $L=-\Delta_\sigma+\gamma_d$, acting on $H^2_0(\omega)$. To prove \eqref{eq:R1} it is convenient to use the Emden-Fowler transform of $u$, which is defined by
\[
\tilde u(t,\sigma)=e^{\frac{4-d}2t}\,u(e^{-t}\sigma)\,.
\]
By direct computations, see \cite{CM2026}, one gets
\begin{equation}
\label{eq:globalgrad}
\begin{split}
\int\limits_{\mathcal C}\left(\Delta u\right)^2dx&=\iint\limits_{\mathbb R\times\omega}\left(L\tilde u\right)^2dt\,d\sigma+
\iint\limits_{\mathbb R\times\omega}\Big[\left(\tilde u_{tt}\right)^2
+2|\nabla_{\!\sigma}(\partial_t\tilde u)|^2+2\Big[\Big(\frac{d-2}2\Big)^2+1\Big]\left(\partial_t\tilde u\right)^2\Big]dt\,d\sigma\\
&\ge\iint\limits_{\mathbb R\times\omega}\left(L\tilde u\right)^2dt\,d\sigma+2\iint\limits_{\mathbb R\times\omega}\left(\partial_t\tilde u\right)^2dt\,d\sigma\\
&=\int\limits_\mathcal C|x|^{-4}(Lu)^2\,dx+
2\int\limits_\mathcal C|x|^{-4}\left[\nabla u\cdot x+\frac{d-4}{2}u\right]^2dx\,.
\end{split}
\end{equation}
Thus
$$
\int\limits_{\mathcal C}\left(\Delta u\right)^2dx\ge\int\limits_\mathcal C|x|^{-4}(Lu)^2\,dx+
2\int\limits_{\mathcal C_{r_1}^{r_2}}|x|^{-4}\left[\nabla u\cdot x+\frac{d-4}{2}u\right]^2dx\,,
$$
and the elementary inequality $(a+b)^2\ge\frac{a^2}2-b^2$ gives
 \eqref{eq:R1}.
\QED

Although not necessary for the proof of our main result, we highlight a consequence of the argument in the proof of  Lemma \ref{L:localgrad_R1}, of independent interest.

\begin{Corollary}[Improved Rellich inequality]
\label{C:Roberta}
For any $u\in D^2_0(\mathcal C)$ it holds that 
\begin{equation}\label{eq:R2}
\int_\mathcal C(\Delta u)^2\,dx-
\mu_0(\mathcal C)\int_{\mathcal C}|x|^{-4}u^2\,dx\ge 
2\left[\int_\mathcal C|x|^{-4}(\nabla u\cdot x)^2\,dx -\Big(\frac{d-4}{2}\Big)^2
\int_\mathcal C|x|^{-4}u^2\,dx\right].
\end{equation}
\end{Corollary}

\proof
We can assume that $u\in C^\infty_c(\mathcal C)$. Using spherical coordinates $r,\sigma$ in $\R^d$, for any $r>0$ we have that
\begin{equation}
\label{eq:dopo}
\int_\omega (L u)^2\,d\sigma\ge m_d(\omega) \int_\omega u^2\,d\sigma =\mu_0(\mathcal{C})\int_\omega u^2\,d\sigma\,,
\end{equation}
in view of \eqref{md(omega)}--\eqref{m(omega)=mu(C)}. Multiplying \eqref{eq:dopo} by $r^{d-5}$ and integrating in the $r$ variable on $(0,\infty)$, one gets
\begin{equation}
\label{eq:dopo2}
\int_\mathcal C|x|^{-4}(L u)^2\,dx
\ge\mu_0(\mathcal C)\int_\mathcal C|x|^{-4}u^2\,dx\,,
\end{equation}
which, together with \eqref{eq:globalgrad}, leads to
\[
\int_{\mathcal C}\left(\Delta u\right)^2dx-\mu_0(\mathcal C)\int_\mathcal C|x|^{-4}u^2\,dx\ge2\int\limits_\mathcal C|x|^{-4}\left[\nabla u\cdot x+\frac{d-4}{2}u\right]^2dx\,.
\]
Integration by parts in the right hand side yields \eqref{eq:R2}. 
\QED

\begin{Remark}
\label{R:Roberta}
Inequality \eqref{eq:R2} explains why the infimum $\mu_0(\mathcal C)$ is not attained (this fact was already proved in \cite{CM2012}), as the right hand side is positive for any nontrivial function $u$. 
Indeed, denoting $u_r$ the radial derivative of $u$, for any 
$u\in D^1_0(\mathcal C)\setminus\{0\}$ (with obvious notation), we have
\[
\int_\mathcal C|x|^{-4}(\nabla u\cdot x)^2\,dx=\int_\omega d\sigma\int_0^\infty r^{d-3}u_r^2\,dr>\left(\frac{d-4}2\right)^{\!2}\int_\omega d\sigma\int_0^\infty r^{d-5}u^2\,dr=\left(\frac{d-4}2\right)^{\!2}\int_\mathcal C|x|^{-4}u^2\,dx,
\]
by the 1-dimensional Hardy inequality.
\end{Remark}

The following inequality will play a key role in the proof of Theorem \ref{cone+}.

\begin{Lemma}\label{L:localgrad_R2}
Let $\mathcal C$ be a cone in $\R^d$ and for $0\le r_1<r_2\le\infty$, let $\mathcal C_{r_1}^{r_2}=\mathcal C\cap\{r_1<|x|<r_2\}$. There exists a constant $C_1\ge 0$, depending only on $d$ and $\mu_0(\mathcal C)$, such that for  $u\in  D^2_0(\mathcal C)$ it holds that
\begin{equation}
\label{eq:localgrad}
\int\limits_{\mathcal C_{r_1}^{r_2}}|x|^{-2}\left|\nabla u\right|^2dx\le \int\limits_\mathcal C(\Delta u)^2\,dx-
\mu_0(\mathcal C)\int\limits_{\mathcal C}|x|^{-4}u^2\,dx+C_1\int\limits_{\mathcal C_{r_1}^{r_2}}|x|^{-4}u^2\,dx\,.
\end{equation}
\end{Lemma}

\proof
We can assume that $u\in C^\infty_c(\mathcal C)$. As in the proof of Lemma \ref{L:localgrad_R1} we set
$\omega=\mathcal C\cap \S^{d-1}$ and $L=-\Delta_\sigma+\gamma_d$. We use spherical coordinates $r>0$, $\sigma\in \omega$, to estimate, for any $r\in(r_1,r_2)$,
\[
\int_\omega\left|\nabla_{\!\sigma} u\right|^2d\sigma
= \int_\omega u\,Lu\,d\sigma -\gamma_d \int_\omega u^2\,d\sigma
\le \frac12 \int_\omega (Lu)^2\,d\sigma+\Big(\frac12-\gamma_d\Big)\int_\omega u^2\,d\sigma\,,
\]
by Young's inequality. 
Multiplying by $r^{d-5}$ and integrating in the radial variable we get 
\[
\begin{aligned}
\int\limits_{\mathcal C_{r_1}^{r_2}}|x|^{-4}|\nabla_{\!\sigma} u|^2\,dx&=
\int\limits_{r_1}^{r_2} r^{d-5}\,dr\int\limits_\omega\left|\nabla_{\!\sigma} u\right|^2d\sigma
 \\
&\le\frac12 \int\limits_{r_1}^{r_2} r^{d-5}\,dr 
\Big[\int\limits_\omega (Lu)^2\,d\sigma-\mu_0(\mathcal C)\int\limits_\omega u^2\,d\sigma\Big]
+\frac{1-2\gamma_d+\mu_0(\mathcal C)}{2}\int\limits_{r_1}^{r_2} r^{d-5}\,dr\int_\omega u^2\,d\sigma\\
&\le
\frac12 \Big[\int\limits_{\mathcal C} |x|^{-4}(Lu)^2\,dx
- \mu_0(\mathcal C)\int\limits_{\mathcal C} |x|^{-4}u^2\,dx\Big]
+\frac{1-2\gamma_d+\mu_0(\mathcal C)}{2}
\int\limits_{\mathcal C_{r_1}^{r_2}} |x|^{-4} u^2\,dx\,,
\end{aligned}
\]
where we used \eqref{eq:dopo} to get the last inequality. Since $|\nabla u|^2=|x|^{-2}\left[(\nabla u\cdot x)^2+|\nabla_{\!\sigma}u|^2\right]$, 
it follows that
\[\begin{split}
\int\limits_{\mathcal C_{r_1}^{r_2}}|x|^{-2}|\nabla u|^2\,dx
&\le \frac12 \Big[\int\limits_{\mathcal C} |x|^{-4}(Lu)^2\,dx
- \mu_0(\mathcal C)\int\limits_{\mathcal C} |x|^{-4}u^2\,dx\Big] 
\\
&\quad+\int\limits_{\mathcal C_{r_1}^{r_2}}|x|^{-4}(\nabla u\cdot x)^2\,dx
+\frac{1-2\gamma_d+\mu_0(\mathcal C)}{2}
\int\limits_{\mathcal C_{r_1}^{r_2}} |x|^{-4} u^2\,dx\,.
\end{split}
\]
Comparing with \eqref{eq:R1} we get
\[
\begin{split}
&\int\limits_\mathcal C(\Delta u)^2\,dx-\mu_0(\mathcal C)\int\limits_{\mathcal C}|x|^{-4}u^2
-\int\limits_{\mathcal C_{r_1}^{r_2}}|x|^{-2}|\nabla u|^2\,dx\\
&\qquad\ge
\frac12\Big[\int\limits_{\mathcal C} |x|^{-4}(Lu)^2\,dx
- \mu_0(\mathcal C)\int\limits_{\mathcal C} |x|^{-4}u^2\,dx\Big] -
\frac{1-2\gamma_d+\mu_0(\mathcal C)+(d-4)^2}{2}\int\limits_{\mathcal C_{r_1}^{r_2}} |x|^{-4} u^2\,dx\,.
\end{split}
\]
The conclusion follows, thanks to \eqref{eq:dopo2}.
\QED

In the following lemma we construct a minimizing sequence for $\mu_0(\mathcal C)$ with estimate of the error, which will be crucially used in the next section.   

\begin{Lemma}
\label{L:mininizing-sequences-cone}
Let $\mathcal C$ be a  cone in $\R^d$ and let $\omega=\mathcal C\cap \mathbb S^{d-1}$. There
exists a constant $\widehat C>0$ and a sequence $(u_n)\subset D^2_0(\mathcal C)$ such that
\begin{gather}
\label{hatun}
\int_{\mathcal C}\left|x\right|^{-4}u_n^2\,dx=1\,,\quad
\int_{\mathcal C}\left(\Delta u_n\right)^2dx=\mu_0(\mathcal C)+O(n^{-2})\,,\\
\label{hatun2}
u_n(x)=\frac{\widehat C}{\sqrt n}\,|x|^{\frac{4-d}{2}}\f\left(\frac{x}{|x|}\right)~~\text{ in~~$\mathcal C\cap\{e^{-n}<|x|<e^n\}$\,,}
\end{gather}
where $\f\in H^2_0(\omega)$ achieves the infimum in \eqref{md(omega)}, and has unit norm in $L^2(\omega)$.
\end{Lemma}

\proof
Take a $C^\infty$ function $\chi\colon\R\to\left[0,1\right]$ such that $\chi=1$ on $\left[-1,1\right]$ and $\chi=0$ on $\R\setminus\left(-2,2\right)$. For every integer $n\ge 1$ let
\[
\chi_n(\left|x\right|)=\chi\left(\frac{\log\left|x\right|}n\right)=
\begin{cases}1&\text{ as $e^{-n}\le\left|x\right|\le e^n$}\\ 0&\text{ as $\left|x\right|\le e^{-2n}$ or $\left|x\right|\ge e^{2n}.$}\end{cases}
\]
Note that
\[
\left|\chi_n'(\left|x\right|)\right|\le \frac{C}{n\left|x\right|}\quad\text{and}\quad\left|\chi_n''(\left|x\right|)\right|\le \frac{C}{n\left|x\right|^2}.
\]
Let
\begin{equation*}
\label{unnn}
\widehat u_n(x)=\chi_n(\left|x\right|)\left|x\right|^{\frac{4-d}2}\varphi\left(\frac x{\left|x\right|}\right)\,,
\end{equation*}
where  $\varphi\in H^2_0(\omega)$ is as in the statement. 

Notice that $\widehat u_n\in D^2_0(\mathcal C)$ has  compact support in $\mathcal C\cap\{e^{-2n}\le|x|\le e^{2n}\}$
and that
$$-\Delta \widehat u_n = |x|^{-\frac{d}{2}}\left(-\Delta_\sigma\f+\gamma_d\f\right)\quad
\text{
in $\mathcal C_n:= \mathcal C\cap \{e^{-n}<|x|<e^n\}$.}
$$
Further, by \eqref{m(omega)=mu(C)}, we have
\[
\int_{\mathcal C_n}\left(\Delta \widehat u_n\right)^2dx=2n\,\mu_0(\mathcal C)
\quad\text{and}\quad
\int_{T_n^\pm}\left(\Delta \widehat u_n\right)^2dx\le\frac {C}n
\]
with $C>0$ independent of $n$, where the transition sets $T_n^\pm$ are defined by
\[
T_n^-=\mathcal C\cap\{e^{-2n}<\left|x\right|<e^{-n}\}\,,\quad
T_n^+=\mathcal C\cap\{e^{n}<\left|x\right|<e^{2n}\}\,.
\]
In addition,
\[
\int_{\mathcal C_n}\left|x\right|^{-4}\widehat u_n^2\,dx=2n\quad\text{and}\quad \int_{\mathcal C}\left|x\right|^{-4}\widehat u_n^2\,dx=n\left\|\chi\right\|_{L^2(\R)}^2\,.
\]
Thus
\[
\mu_0(\mathcal C)\le J_0(\widehat u_n)
\le\frac{\displaystyle\int_{\mathcal C}\left(\Delta \widehat u_n\right)^2dx}{\displaystyle\int_{\mathcal C_n}\left|x\right|^{-4}\widehat u_n^2\,dx}\le \mu_0(\mathcal C)+O\big(n^{-2}\big).
\]
Setting $\widehat C=\left\|\chi\right\|_{L^2(\R)}^{-1}$, we have that the sequence $u_n=\||x|^{-2}\widehat u_n\|_{L^2}^{-1}\,\widehat u_n$ satisfies \eqref{hatun}  and \eqref{hatun2}.
\QED

In fact, we can extend the construction carried out in the previous proof to obtain a minimizing sequence that exhibits an ineliminable dichotomy phenomenon. This severe lack of compactness occurs because the problem under consideration is linear and dilation invariant. The next result follows by a direct computation. 

\begin{Proposition}\label{L:severe-dichotomy}
Let $(u_n)$ be the minimizing sequence defined in \eqref{hatun2}. For every $n,j\in\mathbb N$, set
\[
R_j=e^{5nj}
\qquad\text{and}\qquad
u_{n,j}(x)=R_j^{\frac{4-d}{2}}u_n\left(\frac{x}{R_j}\right).
\]
Let $(a_j)_{j\ge1}$ be any sequence of positive numbers satisfying
\[
\sum_{j=1}^\infty a_j^2<+\infty,
\]
and define
\[
v_n:=\sum_{j=1}^\infty a_j u_{n,j}.
\]
Then $(v_n)$ is a minimizing sequence for $\mu_0(\mathcal C)$, and each $v_n$  is the sum of infinitely many nontrivial functions with mutually disjoint supports. 
\end{Proposition}

In the second part of this Section we deal with minimization problems for $\mu_\lambda(\mathcal C\setminus K)$, where $\mathcal C$ is a cone, $K$ is a (possibly empty) closed set. 

\begin{Lemma}\label{L:C-K}
Let  $\mathcal C$ be a cone and let $K\subset\overline{\mathcal C}$ be closed. 
\begin{itemize}
\item[(i)] If $K$ is bounded or if $0\not\in K$, then $\mu_0(\mathcal C\setminus K)=\mu_0(\mathcal C)$ and is not attained in $D^2_0(\mathcal C\setminus K)$. 
\item[(ii)] If $0\not\in K$, then $\mu_\lambda(\mathcal C\setminus K)=\mu_0(\mathcal C)$ for any $\lambda<0$ and is not attained in $H^2_0(\mathcal C\setminus K)$. 
\item[(iii)] If $K$ is bounded, then $\mu_\lambda(\mathcal C\setminus K)=-\infty$ for any $\lambda>0$. 
\end{itemize} 
\end{Lemma}

\proof
Via extension by 0,  $D^2_0(\mathcal C\setminus K)$ and $H^2_0(\mathcal C\setminus K)$ are subspaces of $D^2_0(\mathcal C)$.  Then 
\begin{equation}\label{eq:one-inequality}
\mu_\lambda(\mathcal C\setminus K)\ge \mu_0(\mathcal C)
\end{equation} 
for every $\lambda\le 0$. For $\varepsilon>0$ let $u\in C^\infty_c(\mathcal C)\setminus\{0\}$ be such that $J_0(u)\le \mu_0(\mathcal C)+\varepsilon$. For $r>0$ let 
\[
u^r(x)=u(rx)\,.
\] 

If $0\not\in K$, then $u^r\in C^\infty_c(\mathcal C\setminus K)$ for $r>0$ large enough. Then, for $\lambda\le 0$
\begin{equation}\label{yields}
\mu_\lambda(\mathcal C\setminus K)\le J_\lambda(u^r)=J_0(u)-\lambda r^{-4}\frac{\displaystyle\int_\mathcal Cu^2\,dx}{\displaystyle\int_\mathcal C|x|^{-4}u^2\,dx}\le\mu_0(\mathcal C)+\varepsilon-\lambda r^{-4}\frac{\displaystyle\int_\mathcal Cu^2\,dx}{\displaystyle\int_\mathcal C|x|^{-4}u^2\,dx}.
\end{equation}
Letting $r\to\infty$, we obtain  $\mu_\lambda(\mathcal C\setminus K)\le \mu_0(\mathcal C)+\varepsilon$. By the arbitrariness of $\varepsilon>0$ and by \eqref{eq:one-inequality} we obtain that $\mu_\lambda(\mathcal C\setminus K)= \mu_0(\mathcal C)$. 
The infimum $\mu_\lambda(\mathcal C\setminus K)$ is not attained as well. Indeed, if $u$ were a minimizer for $\mu_\lambda(\mathcal C\setminus K)$,  it would be also a minimizer for $\mu_0(\mathcal C)$, contradicting  Remark \ref{R:Roberta}. Thus, we proved $(ii)$ and $(i)$, in case $0\notin K$.

To complete the proof, let $K$ be bounded. In this case we have that $u^r\in C^\infty_c(\mathcal C\setminus K)$ for $r>0$  small enough. Considering the equality in \eqref{yields}, we see that $J_\lambda(u^r)\to-\infty$ as $r\to 0$, for any fixed $\lambda>0$. Thus, $(iii)$ holds. 
In the case $\lambda=0$, we have 
\[
\mu_0(\mathcal C\setminus K)\le J_0(u^r)=J_0(u)\le \mu_0(\mathcal C)+\varepsilon
\] 
and we can complete the argument as before.  The Lemma is  proved.
\QED

\begin{Corollary}\label{cone-}
Let $\mathcal C$ be a cone in $\R^d$ and let $K$ be a (possibly empty) compact subset of $\R^d\setminus\{0\}$. 
Then, \eqref{eq:mu-cone-} holds and the infimum $\mu_\lambda(\mathcal C\setminus K)$ is never attained.
\end{Corollary}

\section{Preliminaries for problems on bulging cones}\label{S:cone+}

In this Section we assume that $\Omega$ is a domain in $\R^d$ of the form \eqref{eq:Omega=cone+}.

\begin{Lemma}[weighted interpolation]\label{L:interp}
Let $u\in D^2_0(\Omega)$. Then
\begin{equation}\label{eq:interp}
\int_\Omega|x|^{-2}|\nabla u|^2\,dx \le\left[\int_\Omega|x|^{-4}u^2\,dx\right]^{\frac12}\left[\int_\Omega(\Delta u)^2\,dx\right]^{\frac12}+|d-4|\int_\Omega|x|^{-4}u^2\,dx\,.
\end{equation}
\end{Lemma}

\proof
Let $u\in C^\infty_c(\Omega)$. Integration by parts gives
\[
\int_\Omega |x|^{-2}|\nabla u|^2\,dx=-\int_\Omega|x|^{-2}u\,\Delta u\,dx-(d-4)\int_\Omega|x|^{-4}u^2\,dx\, .
\]
Then, by the Cauchy-Schwarz inequality, one obtains \eqref{eq:interp}. A density argument 
readily yields \eqref{eq:interp} for any $u\in D^2_0(\Omega)$.\QED

\begin{Lemma}[partition of unity]\label{L:partition}
Let $0<r<1<R$. There exist radially symmetric functions $\varphi_0,\varphi,\varphi_\infty\in C^\infty(\mathbb R^d,[0,1])$, such that
\begin{equation}
\label{01}
\varphi_0=\begin{cases}1&\text{on }B_{r^2}\\0&\text{on }\R^d\setminus B_r\,,\end{cases}\qquad
\varphi=\begin{cases}1&\text{on }\{r\le|x|\le R\}\\0&\text{on }B_{r^2}\cup(\R^d\setminus B_{R^2})\,,\end{cases}
\qquad\varphi_\infty=\begin{cases}0&\text{on }B_R\\1&\text{on }\R^d\setminus B_{R^2}\,,\end{cases}
\end{equation}
and such that, setting $\Phi=(\varphi_0,\varphi,\varphi_\infty)\in C^\infty(\R^d,\R^3)$, we have
\begin{gather}\label{+++1}
\varphi_0^2+\varphi^2+\varphi_\infty^2=|\Phi|^2=1\,,\\
\label{partition-estimates}
|\nabla\Phi|^2\le\frac{C_\ell}{|x|^2}\,,\qquad|\Delta\Phi|^2\le\frac{C_\ell}{|x|^4}\,,\qquad|\Delta(|\nabla\Phi|^2)|\le\frac{C_\ell}{|x|^4}\,,
\end{gather}
where 
\begin{equation}\label{C1}
C_\ell=\frac{C}{\ell^2}\max\{1,\ell^{-2}\},
\quad\text{with}\quad\ell:=\min\{|\log r|,\log R\},
\end{equation}
and $C$ is a constant depending only on $d$. In particular $C_\ell\le C/\ell^2$ if $\ell\ge1$.
\end{Lemma}

\proof
Fix  $\eta\in C^\infty(\R,[0,1])$ with $\eta=0$ on $(-\infty,1]$ and $\eta=1$ on $[2,\infty)$, and put
\[
\begin{array}{lll}
\chi_0(x):=\eta\left(\dfrac{\log\left|x\right|}{\log r}\right),
&
\chi_\infty(x):=\eta\left(\dfrac{\log\left|x\right|}{\log R}\right),
&
\chi:=1-\chi_0-\chi_\infty\,, \vspace{0.2cm}
\\
\varphi_0:=\dfrac{\chi_0}{\sqrt{\chi_0^2+\chi_\infty^2+\chi^2}}\,,\qquad
&
\varphi_\infty:=\dfrac{\chi_\infty}{\sqrt{\chi_0^2+\chi_\infty^2+\chi^2}}\,,\qquad
&
\varphi:=\dfrac{\chi}{\sqrt{\chi_0^2+\chi_\infty^2+\chi^2}}\,.
\end{array}
\]
Then \eqref{+++1} and \eqref{01} plainly follow. 
The vectorfield $\Phi$ is nonconstant only on the transition annuli 
$$
T_0=\{r^2\le|x|\le r\}\quad\text{and}\quad T_\infty=\{R\le|x|\le R^2\}.
$$ 
On $T_0$ we have $\chi_\infty=0$, $\chi=1-\chi_0$, so that $\varphi_0=g_0(\log|x|/\log r)$, $\varphi=g_1(\log|x|/\log r)$, $\varphi_\infty=0$, with 
\[
g_0:=\frac{\eta}{\sqrt{\eta^2+(1-\eta)^2}},\qquad g_1:=\frac{1-\eta}{\sqrt{\eta^2+(1-\eta)^2}} .
\]
Similarly, on $T_\infty$ we have $\varphi_0=0$, $\varphi=g_1(\log|x|/\log R)$, $\varphi_\infty=g_0(\log|x|/\log R)$. The functions $g_0,g_1$ are smooth and depend only on $\eta$, and they are constant outside $[1,2]$, so they are bounded with all their derivatives. Direct computations can be carried out to derive the estimates \eqref{partition-estimates}.
\QED

\begin{Lemma}[splitting lemma]\label{L:splitting}
Let $0<r<1<R$, and let $\varphi_0,\varphi,\varphi_\infty$ be as in Lemma~\ref{L:partition}. For $u\in D^2_0(\Omega)$ let
\[
v^0=\varphi_0u\,,\qquad v=\varphi u\,,\qquad v^\infty=\varphi_\infty u\,.
\]
Then
\begin{equation}\label{eq:remainder-estimate}
\int_\Omega(\Delta u)^2\,dx-
\int_\Omega\left[(\Delta v^0)^2+(\Delta v)^2+(\Delta v^\infty)^2\right]dx\ge - 10\,C_\ell\int_{T}\left[|x|^{-2}|\nabla u|^2+|x|^{-4}u^2\right]dx\,,
\end{equation}
where $T=\left(\{r^2\le|x|\le r\}\cup\{R\le|x|\le R^2\}\right)\cap\Omega$ and 
$C_\ell$ is given in \eqref{C1}.  
\end{Lemma}
\proof
It is not restrictive to assume that $u\in  C^\infty_c(\Omega)$. 
Let us introduce the vectorfields $V=u\Phi$ and $W=\Delta V-\left(\Delta u\right)\Phi$. 
Then, by \eqref{+++1},
\[\begin{split}
\int_\Omega\left[(\Delta v^0)^2+(\Delta v)^2+(\Delta v^\infty)^2\right]dx&=\int_\Omega\left|\Delta V\right|^2dx\\&=\int_\Omega\left|(\Delta u)\Phi+W\right|^2dx\\
&=\int_\Omega(\Delta u)^2\,dx+2\int_\Omega\left(\Delta u\right)\Phi\cdot W\,dx+\int_\Omega\left|W\right|^2dx\,.
\end{split}\]
Since $W_i=2\nabla u\cdot\nabla \Phi_i+u\Delta\Phi_i$ (with obvious meaning), then \eqref{+++1} gives
\[
W\cdot \Phi=u\,\Delta\Phi\cdot\Phi=-u\,|\nabla\Phi|^2.
\]
Moreover,  the vectorfield $W$ is nonzero only on the transition region $T$ and therefore
\[
\int_\Omega\left[(\Delta v^0)^2+(\Delta v)^2+(\Delta v^\infty)^2\right]dx=\int_\Omega(\Delta u)^2\,dx-2
\int_T(\Delta u)\,u\,|\nabla\Phi|^2\,dx+\int_T\left|W\right|^2dx\,.
 \]
Integration by parts gives 
\[
\int_T\left[2\,|\nabla\Phi|^2\left|\nabla u\right|^2+\nabla(|\nabla\Phi|^2)\cdot\nabla(u^2)+2\,|\nabla\Phi|^2\,u\,\Delta u\right]dx=2\int_{T}\mathrm{div}\left(|\nabla\Phi|^2\,u\nabla u\right)dx=0\,.
\]
Hence
 \[
 \int_\Omega\left[(\Delta v^0)^2+(\Delta v)^2+(\Delta v^\infty)^2\right]dx=\int_\Omega(\Delta u)^2\,dx
 +
 \int_T\left[2\,|\nabla\Phi|^2\left|\nabla u\right|^2-u^2\Delta(|\nabla\Phi|^2)\right]dx
 +\int_\Omega\left|W\right|^2dx,
 \]
and the conclusion follows from \eqref{partition-estimates}. 
\QED

\begin{Lemma}\label{L:inf-Omega>0}
If $\Omega$ is a domain in $\R^d$ as in \eqref{eq:Omega=cone+}, then $\mu_0(\Omega)>0$.
\end{Lemma}

\proof
By contradiction, assume that $\mu_0(\Omega)=0$.\footnote{This can happen only if $d=2$ or $d=4$, as  $\Omega\subset \R^d\setminus\{0\}$ and $\mu_0(\R^d\setminus\{0\})= \gamma_d^2>0$
for $d\notin\{2,4\}$.} The assumption on $\Omega$ forces the underlying cone $\mathcal C$ to be strictly contained in $\R^d\setminus\{0\}$, hence $\mu_0(\mathcal C)>0$. Let $r_0,R_0\in\left(0,\infty\right)$ be such that
\begin{equation}
\label{rR}
\Omega\cap B_{r_0}=\mathcal C\cap B_{r_0}\quad\text{and}\quad\Omega\setminus{B_{R_0}}=\mathcal C\setminus{B_{R_0}}\,.
\end{equation}
It is not restrictive to assume $r_0<1<R_0$. 
Let $(u_n)_n\subset C^\infty_c(\Omega)\setminus\{0\}$ be a sequence such that 
\begin{equation}\label{un1}
\int_{\Omega}\left(\Delta u_n\right)^2dx\to 0\qquad\text{and}\qquad \int_{\Omega}\left|x\right|^{-4}u_n^2\,dx=1\,.
\end{equation}
Hence, $(u_n)$ is bounded in $D^2_0(\Omega)$ and, up to a subsequence, $u_n\to u$ weakly in $D^2_0(\Omega)$. After extending $u_n$ by $0$ outside $\Omega$, we also have that 
$u_n$ converges weakly in $L^2(\R^d,|x|^{-4}dx)$ to a function $u$, which is harmonic in $\R^d\setminus\{0\}$.
Using expansion in spherical harmonics, one readily infers that $u\equiv 0$, because $u\in L^2(\R^d,|x|^{-4}dx)$.
Therefore, the Rellich theorem gives
\begin{equation}
\label{compattezza-anelli}
u_n\to 0\text{ strongly in $H^1(\Omega\cap\{r<|x|<R\})$ for any $0<r<R$. }
\end{equation}
Choose
\[
r=\frac{r_0}{2},\qquad R=2R_0\,,
\]
and let $\varphi_0,\varphi,\varphi_\infty$, $T$ and $C_\ell$ be given by Lemma~\ref{L:partition}. Then set 
\[
v^0_n:=\varphi_0u_n,\qquad v^\infty_n:=\varphi_\infty u_n,\qquad v_n:=\varphi u_n\,.
\]
By \eqref{01} and \eqref{+++1}, we have
\begin{gather*}
\nonumber
v^0_n\in C^\infty_c(\mathcal C\cap B_{r})\,,\qquad v^\infty_n\in C^\infty_c(\mathcal C\setminus B_{R})\,,\qquad v_n\in C^\infty_c(\Omega\cap\{r^2<|x|<R^2\})\,,
\\
\label{weghted-L2}
\int_\Omega|x|^{-4}u_n^2\,dx=\int_{\mathcal C}|x|^{-4}(v^0_n)^2\,dx+\int_{\Omega}|x|^{-4}v_n^2\,dx+\int_{\mathcal C}|x|^{-4}(v^\infty_n)^2\,dx\,.
\end{gather*}
Moreover, by Lemma~\ref{L:splitting} and by \eqref{compattezza-anelli}, we can estimate the error
\begin{equation}\begin{split}\label{esti}
\int_\Omega(\Delta u_n)^2\,dx-\int_{\Omega}\left[(\Delta v^0_n)^2+(\Delta v_n)^2+(\Delta v^\infty_n)^2\right]dx
\ge - C\int_T\left(|x|^{-2}|\nabla u_n|^2+|x|^{-4}u_n^2\right)dx=o(1)\,.
\end{split}\end{equation}
Finally, since $\operatorname{supp}\varphi\subset\{r^2\le|x|\le R^2\}$, we have 
\[
\int\limits_{\Omega}|x|^{-4}v_n^2\,dx\le\int\limits_{\Omega\cap\{r^2\le|x|\le R^2\}}|x|^{-4}u_n^2\,dx=o(1)
\]
again by \eqref{compattezza-anelli}. 
Therefore
\begin{equation}\label{ooo1}
1=\int_\Omega |x|^{-4}u_n^2\,dx=\int_{\mathcal C}|x|^{-4}(v^0_n)^2\,dx+
\int_{\mathcal C}|x|^{-4}(v^\infty_n)^2\,dx+o(1)
\end{equation}
by \eqref{+++1}. 
Now, using \eqref{un1}, \eqref{esti},  the definition of $\mu_0(\mathcal C)$, 
 and lastly \eqref{ooo1}, we have that
\[
\begin{aligned}
o(1)&=\int_\Omega(\Delta u_n)^2\,dx\\
&\ge\int_{\mathcal C}(\Delta v^0_n)^2\,dx+\int_{\Omega}(\Delta v_n)^2\,dx+\int_{\mathcal C}(\Delta v^\infty_n)^2\,dx+o(1)\\
&\ge\mu_0(\mathcal C)\int_{\mathcal C}|x|^{-4}(v^0_n)^2\,dx+\mu_0(\mathcal C)\int_{\mathcal C}|x|^{-4}(v^\infty_n)^2\,dx+o(1)\\
&=\mu_0(\mathcal C)+o(1)\,,
\end{aligned}
\]
that is $\mu_0(\mathcal C)=0$, a contradiction. This concludes the proof.\QED

Recall that 
$\mu_0(\Omega)\le\mu_0(\mathcal C)$
by (\ref{dis:large}). 
Indeed, in the next Lemma we prove that the strict inequality holds for smooth cones. This will be essential to guarantee that any minimizing sequence for $\mu_0(\Omega)$ is compact, see Lemma \ref{L:compactness} below. 

\begin{Lemma}\label{strict} 
Let $\Omega$ be a domain in $\R^d$ as in \eqref{eq:Omega=cone+} and assume that $\mathcal C$ is smooth, that is, $\mathcal C\cap \S^{d-1}$ is a smooth domain in $\S^{d-1}$.  
Then
\begin{equation}\label{muOmega<muC}
\mu_0(\Omega)<\mu_0(\mathcal C).
\end{equation}
\end{Lemma}
\proof
Let $(u_n)\subset D^2_0(\mathcal C)$ be the sequence given by Lemma \ref{L:mininizing-sequences-cone}. 
We will find a function $v\in D^2_0(\Omega)$ with support in a neighborhood of a point $x_0\in\partial\mathcal C\cap\Omega$, a large integer $n$, and a small $t_n>0$ such that
\begin{equation}\label{bersaglio}
\int_\Omega\left(\Delta(u_n+t_n v)\right)^2dx<\mu_0(\mathcal C)\int_\Omega\left|x\right|^{-4}(u_n+t_n v)^2\,dx\,.
\end{equation}
This  readily implies \eqref{muOmega<muC}. 

\medskip
Extending $u_n$ by $0$ outside $\mathcal C$, we have that $u_n\in D^2_0(\Omega)$ for any $n\ge1$.
We introduce the quadratic form
\[
\mathcal R(u)=\int_\Omega\left(\Delta u\right)^2dx-\mu_0(\mathcal C)\int_\Omega\left|x\right|^{-4}u^2\,dx~,\quad
u\in D^2_0(\Omega)\,.
\]
We know that there exists a constant $\widehat C$, not depending on $n$, such that
\[
u_n=\frac{\widehat C}{\sqrt{n}}\,
\overline u~~\text{ in~~$\mathcal C\cap\{e^{-n}<|x|<e^n\}$\,,\quad where\quad}
\overline u(x)=\,|x|^{\frac{4-d}{2}}\f\left(\frac{x}{|x|}\right)\,,
\]
and where $\varphi\in H^2_0(\omega)$ achieves the infimum in \eqref{md(omega)}.

Let $x_0\in\partial\mathcal C$, $r_0>0$ and $n_0\in\N$ be such that 
$B_{r_0}(x_0)\subset\Omega\cap\{e^{-n_0}<\left|x\right|<e^{n_0}\}$. Then
\begin{equation}
\label{eq:bio}
\Delta^2 {u_n}=\mu_0(\mathcal C)\left|x\right|^{-4}{u_n}~,\quad \text{on $\mathcal C\cap \{e^{-n_0}<\left|x\right|<e^{n_0}\}$,}
\end{equation}
provided that $n\ge n_0$.
Let  $v\in C^\infty_c(B_{r_0}(x_0))$ to be fixed later.  Our aim is to test (\ref{eq:bio}) with $v$.
Since $\text{supp} (u_n)\cap \text{supp}(v)\subset \overline{\mathcal C}\cap B_{r_0}(x_0)$ and since $\partial\mathcal C\cap B_{r_0}(x_0)$ is smooth, we can  integrate by parts to get
\[\begin{split}
\int_\Omega\Delta u_n\,\Delta v\,dx
&=\mu_0(\mathcal C)\int_{\mathcal C_{n_0}}\left|x\right|^{-4}{u_n}v\,dx+\int_{\partial\mathcal C}\left[\Delta{u_n}\,\partial_\nu v-v\,\partial_\nu(\Delta {u_n})\right]d\sigma\\
&=\mu_0(\mathcal C)\int_\Omega\left|x\right|^{-4} u_nv\,dx+\frac{\widehat C}{\sqrt{n}}\int_{\partial\mathcal C}\left[\Delta \overline{u}\,\partial_\nu v-v\,\partial_\nu(\Delta \overline{u})\right]d\sigma\,.
\end{split}
\]
Hence, 
\[
\mathcal R(u_n+t v)=\mathcal R( u_n)+t\,\frac{2{\widehat C}}{\sqrt{n}}\int_{\partial\mathcal C}\left[\Delta \overline{u}\,\partial_\nu v-v\,\partial_\nu(\Delta \overline{u})\right]d\sigma+t^2\mathcal R(v)\,.
\]
We claim that the function $v$ can be chosen in such a way that
\begin{equation}\label{claimv}
\int_{\partial\mathcal C}\left[\Delta \overline{u}\,\partial_\nu v-v\,\partial_\nu(\Delta \overline{u})\right]d\sigma=-\beta<0\,.
\end{equation}
Assume for a moment that \eqref{claimv} holds true. Then, taking $t=t_n=\varepsilon n^{-\frac12}$, we have
\[
\mathcal R(u_n+t_nv)=\mathcal R( u_n)-\frac{2\varepsilon C\beta}{n}+\frac{\varepsilon^2\mathcal R(v)}{n}
<\mathcal R( u_n)-\frac{\varepsilon C\beta}n\quad\forall n\ge n_0
\]
for some fixed $\varepsilon>0$ sufficiently small and independent of $n$. By \eqref{hatun} we have that $\mathcal R( u_n)=O(n^{-2})$ and then, for $n$ large enough, \eqref{bersaglio} holds.

It remains to prove Claim \eqref{claimv}. More precisely, we show that there exists $v\in C^\infty_c(B_{r_0}(x_0))$ such that
\begin{equation}\label{step3}
\int_{\partial\mathcal C\cap B_{r_0}(x_0)}\left[\Delta \overline u\,\partial_\nu v-v\,\partial_\nu(\Delta \overline u)\right]d\sigma\ne 0.
\end{equation}
This is enough, because, changing $v$ in $-v$ if necessary, we obtain \eqref{claimv}. Let us distinguish two cases:
\begin{itemize}
\item[$(a)$] There exists $x_1\in \partial\mathcal C\cap B_{r_0}(x_0)$ such that $\Delta \overline u(x_1)\ne 0$;
\item[$(b)$] $\Delta \overline u(x)=0$ for every $x\in \partial\mathcal C\cap B_{r_0}(x_0)$.
\end{itemize}
Suppose that case $(a)$ holds. Then, by continuity, there exists $r_1>0$ such that $\overline{B_{r_1}(x_1)}\subset B_{r_0}(x_0)$ and $\Delta \overline u(x)\ne 0$ for every $x\in B_{r_1}(x_1)$.
Since $\mathcal C$ is smooth, there exists a function $v\in C^\infty_c(B_{r_1}(x_1))$ such that 
\[
v=0\text{ on }\partial\mathcal C\cap B_{r_0}(x_0)\quad\text{and}\quad \nabla v(x_1)=\nu\,.
\]
Then
\[
\int_{\partial\mathcal C\cap B_{r_0}(x_0)}\left[\Delta \overline u\,\partial_\nu v-v\,\partial_\nu(\Delta \overline u)\right]\,d\sigma=\int_{\partial\mathcal C\cap B_{r_0}(x_0)}\Delta \overline u\left(\nabla v\cdot\nu\right)d\sigma\ne 0
\]
since $\Delta \overline u$ has constant sign on $\mathrm{supp}(v)\cap\partial\mathcal C$. Hence \eqref{step3} is proved in the case $(a)$. 

Now let us examine the case $(b)$. First, observe that there exists $x_1\in\partial\mathcal C\cap B_{r_0}(x_0)$ where $\partial_\nu(\Delta \overline u)(x_1)\ne 0$. Otherwise $\overline u$ would solve
\[
\begin{cases}\Delta^2\overline u=\mu_0(\mathcal C)\left|x\right|^{-4}\overline u&\text{in $\mathcal C$}\\ \overline u=\partial_\nu \overline u=0&\text{on $\partial\mathcal C$}\\\Delta \overline u=\partial_\nu (\Delta \overline u)=0&\text{on $\partial\mathcal C\cap B_{r_0}(x_0)$.}
\end{cases}
\]
Hence, by the continuation principle, $\overline u\equiv 0$, which is false. By continuity, there exists $r_1>0$ such that $\overline{B_{r_1}(x_1)}\subset B_{r_0}(x_0)$ and $\partial_\nu(\Delta \overline u)(x)\ne 0$ for every $x\in B_{r_1}(x_1)$. In this case we take $v\in C^\infty_c(B_{r_1}(x_1))\setminus\{0\}$ such that $v\ge 0$. Since $\Delta \overline u=0$ on $\partial\mathcal C\cap B_{r_0}(x_0)$, we have
\[
\int_{\partial\mathcal C\cap B_{r_0}(x_0)}\left[\Delta \overline u\,\partial_\nu v-v\,\partial_\nu(\Delta \overline u)\right]\,d\sigma
=-\int_{\partial\mathcal C\cap B_{r_0}(x_0)}v\,\partial_\nu(\Delta \overline u)\,d\sigma
\ne 0\,.
\]
Thus \eqref{step3} is proved also in the case $(b)$. This ends the proof. 
\QED


\section{Compactness and proof of Theorem \ref{cone+}}\label{Proofs-Th-Omega}

\begin{Lemma}[compactness]\label{L:compactness}
If $\lambda\le 0$ and $\mu_\lambda(\Omega)<\mu_0(\mathcal C)$, then $\mu_\lambda(\Omega)$ is attained (in $H^2_0(\Omega)$ as $\lambda<0$, or in $D^2_0(\Omega)$ as $\lambda=0$). 
\end{Lemma}

\proof
We carry out the proof for $\lambda<0$. When $\lambda=0$ the proof is the same with $D^2_0(\Omega)$ instead of $H^2_0(\Omega)$. 
By Ekeland's variational principle, there exists a sequence $(u_n)_n\subset H^2_0(\Omega)\setminus\{0\}$ such that 
\[
J_\lambda(u_n)\to\mu_\lambda(\Omega)\qquad\text{and}\qquad \left\|J'_\lambda(u_n)\right\|\to 0\,.
\]
We can normalize $|x|^{-2}u_n$ in $L^2(\R^d)$, so that
\begin{gather}\label{normaliz}
\int_\Omega\left[\left(\Delta u_n\right)^2-\lambda u_n^2\right]dx\to\mu_\lambda(\Omega)\,,\qquad\int_\Omega\left|x\right|^{-4} u_n^2\,dx=1\,,
\\
\label{PShat}
\left|\int_\Omega\left(\Delta  u_n\Delta v-\lambda u_nv\right)dx-\mu_\lambda(\Omega)\int_\Omega|x|^{-4} u_nv\,dx\right|\le
o(\|v\|)\,,
\end{gather}
uniformly for $v\in H^2_0(\Omega)$.
Since $\lambda<0$, from  \eqref{normaliz} we infer that the sequence $( u_n)$ is bounded in $H^2_0(\Omega)$ and, up to a subsequence, converges weakly to some $u\in H^2_0(\Omega)$. If $u\ne 0$, then, from \eqref{PShat} one easily deduces that $J_\lambda(u)=\mu_\lambda(\Omega)$, that is the conclusion. Thus, we have to show that $u\ne 0$. 

\smallskip

Let $r_0,R_0>0$, with $r_0<1<R_0$, satisfying \eqref{rR}. For $R>\max\{R_0,r_0^{-1},e\}$, let $r=R^{-1}$ and $\varphi^0_R$, $\varphi^{\phantom{0}}_R$, $\varphi^\infty_R$ 
and $C_\ell$
be given by Lemma~\ref{L:partition}. Moreover, set 
\[
T^0_R=\{R^{-2}\le|x|\le R^{-1}\}\qquad\text{and}\qquad T^\infty_R=\{R\le|x|\le R^2\}\,.
\] 
According to  \eqref{C1},  $\ell=\log R>1$ and 
\begin{equation}\label{C1bis}
C_\ell\le \frac{C}{(\log R)^2}\,, 
\end{equation}
with $C$ depending only on the dimension $d$. Set
\[
v^0_n:=\varphi^0_R u_n\,,\qquad v_n:=\varphi^{\phantom{0}}_R u_n\,,\qquad v^\infty_n:=\varphi^\infty_R u_n\,,
\]
compare with Lemma \ref{L:splitting}. 
Since $R^{-1}<r_0$ and $R>R_0$, we have 
\begin{equation}
\label{supporti}
v^0_n\in D^2_0(\mathcal C\cap B_{r_0})\,,\qquad v_n\in D^2_0(\Omega)\,,\qquad v^\infty_n\in D^2_0(\mathcal C\setminus B_{R_0})\,.
\end{equation} 
By \eqref{+++1},
\begin{equation}\label{L2w-hatun}
1=\int_\Omega|x|^{-4} u_n^2\,dx=\int_{\mathcal C}|x|^{-4}(v^0_n)^2\,dx+\int_{\Omega}|x|^{-4}v_n^2\,dx+\int_{\mathcal C}|x|^{-4}(v^\infty_n)^2\,dx\,.
\end{equation}
By \eqref{eq:remainder-estimate}, \eqref{C1bis}, and Lemma \ref{L:interp},  letting $T_R=(T^0_R\cup T^\infty_R)\cap\Omega$, we can estimate
$$
\begin{aligned}
\int_\Omega(\Delta u_n)^2dx&-\int_{\Omega}\left[(\Delta v^0_n)^2+(\Delta v^{\phantom{0}}_n)^2+(\Delta v^\infty_n)^2\right]dx\nonumber\\
&\ge-\frac{C}{(\log R)^2}\int_{T_R}\left[|x|^{-2}|\nabla u_n|^2+|x|^{-4} u_n^2\right]dx\nonumber\\
&\ge
-\frac{C}{(\log R)^2}\left[
\left(\int_\Omega|x|^{-4} u_n^2\,dx\right)^{\frac12}
\left(\int_\Omega(\Delta  u_n)^2\,dx\right)^{\frac12}
+\left(\left|d-4\right|+1\right)\int_\Omega|x|^{-4} u_n^2\,dx\right]
\end{aligned}
$$
and thus, by  \eqref{normaliz},
\begin{equation}
\int_\Omega(\Delta u_n)^2dx\ge \int_{\Omega}\left[(\Delta v^0_n)^2+(\Delta v^{\phantom{0}}_n)^2+(\Delta v^\infty_n)^2\right]dx-\frac{C}{(\log R)^2}\,,
\label{dddd}
\end{equation}
with $C$ independent of $R$ and $n$. Next, we use \eqref{normaliz}, \eqref{dddd}, \eqref{supporti} together with the definition of
$\mu_0(\cdot)$, and lastly \eqref{L2w-hatun}.
Since $\lambda<0$, for every $R$ large enough we have
\[
\begin{aligned}
\mu_\lambda(\Omega)+o(1)&\ge\int_\Omega(\Delta u_n)^2\,dx\\
&\ge\int_{\mathcal C}(\Delta v^0_n)^2\,dx+\int_\Omega(\Delta v_n)^2\,dx+\int_{\mathcal C}(\Delta v^\infty_n)^2\,dx-\frac{C}{(\log R)^2}\\
&\ge\mu_0(\mathcal C)\int_{\mathcal C}|x|^{-4}(v^0_n)^2\,dx+\mu_0(\Omega)\int_\Omega|x|^{-4}(v_n^{\phantom{0}})^2\,dx+\mu_0(\mathcal C)\int_{\mathcal C}|x|^{-4}(v^\infty_n)^2\,dx-\frac{C}{(\log R)^2}\\
&=\left[\mu_0(\Omega)-\mu_0(\mathcal C)\right]\int_\Omega|x|^{-4}v_n^2\,dx+\mu_0(\mathcal C)-\frac{C}{(\log R)^2},
\end{aligned}
\]
where $o(1)\to0$ as $n\to\infty$. 
Since $\mathrm{supp}\,\varphi_R$ is compactly contained in $\R^d\setminus\{0\}$, then
\[
\int_\Omega|x|^{-4}v_n^2\,dx=\int_\Omega|x|^{-4}\varphi_R^2\,u_n^2\,dx\to\int_\Omega|x|^{-4}\varphi_R^2\,u^2\,dx\quad\text{as $n\to\infty$}
\] 
by Rellich's theorem.
Therefore we obtain
\[
\mu_\lambda(\Omega)-\mu_0(\mathcal C)\ge\left[\mu_0(\Omega)-\mu_0(\mathcal C)\right]\int_\Omega|x|^{-4}\varphi_R^2u^2\,dx-\frac{C}{(\log R)^2}
\]
for every $R>\max\{R_0,r_0^{-1},e\}$.  Recall that $\varphi_R(x)=1$ as $R^{-1}<|x|<R$. Letting $R\to\infty$, thanks to the assumption $\mu_\lambda(\Omega)<\mu_0(\mathcal C)$, and since, in addition, for $\lambda\le 0$, $\mu_0(\Omega)\le\mu_\lambda(\Omega)$, we finally obtain
\[
\int_\Omega|x|^{-4}u^2\,dx\ge\frac{\mu_0(\mathcal C)-\mu_\lambda(\Omega)}{\mu_0(\mathcal C)-\mu_0(\Omega)}>0\,,
\]
hence $u\ne0$. This completes the proof.
 \QED

\noindent
\textbf{Proof of Theorem \ref{cone+}.} 
Arguing as in the proof of Lemma \ref{L:C-K} (iii), we obtain that $\mu_\lambda(\Omega)=-\infty$ for $\lambda>0$.

For any fixed $u\in C^\infty_c(\Omega)\setminus\{0\}$, the map $\lambda\mapsto J_\lambda(u)$ is affine and decreasing, which implies that $\lambda\mapsto \mu_\lambda(\Omega)$ is non increasing and concave on $(-\infty,0]$,
hence continuous on $(-\infty,0)$. Continuity at $\lambda=0$ follows because $\lambda\mapsto\mu_\lambda(\Omega)$ is upper semicontinuous, since is an infimum of affine functions.

Next, let $\lambda^*_\Omega\in[-\infty,0]$ be defined as in \eqref{lambda*}. 

If $\lambda^*_\Omega\in[-\infty,0)$, then 
$\mu_\lambda(\Omega)$ is attained for any $\lambda\in\left(\lambda^*_\Omega,0\right]$
by Lemma \ref{L:compactness}. The strict concavity, hence strict monotonicity, of the mapping $\lambda\mapsto\mu_\lambda(\Omega)$ in the interval $\left[\lambda^*_\Omega,0\right]$ can be proved exactly as in \cite[Theorem 1.1]{CM2026}. 

If $\lambda^*_\Omega>-\infty$ and $\lambda\in(-\infty,\lambda^*_\Omega)$, then 
$\mu_\lambda(\Omega)=\mu_{\lambda^*_\Omega}(\Omega)=\mu_0(\mathcal C)$ by the very definition of $\lambda^*_\Omega$ and 
thanks to (\ref{dis:large}). By contradiction, assume that
$\mu_{\lambda}(\Omega)$ is achieved by some $u\in H^2_0(\Omega)$ having unit norm in $L^2(\Omega;|x|^{-4}dx)$.
Then 
$$
\mu_{\lambda^*_\Omega}(\Omega)\le J_{\lambda^*_\Omega}(u)=J_{\lambda}(u)-({\lambda^*_\Omega}-\lambda)\int_\Omega u ^2\,dx=\mu_{\lambda_0}(\Omega)-(\lambda^*_\Omega-\lambda)\int_\Omega u^2\,dx
<\mu_{\lambda}(\Omega)\,,
$$
hence $\mu_{\lambda^*_\Omega}(\Omega)<\mu_{\lambda}(\Omega)$. This proves claim $(iv)$.

It remains to prove $(i)$. Only to this aim, we use the smoothness assumption on $\mathcal C$.

Firstly, we know that $\lambda^*_\Omega<0$ by Lemma \ref{strict} and thanks to the continuity of 
$\lambda\mapsto \mu_\lambda(\Omega)$ on $(-\infty, 0]$. 

Finally, let us prove that $\lambda^*_\Omega>-\infty$. 
For any $u\in C^\infty_c(\Omega)$, we set 
\[
\mathcal R(u)=\int_\Omega(\Delta u)^2\,dx-\mu_0(\mathcal C)\int_\Omega|x|^{-4}u^2\,dx\,.
\]
Let $r_0,R_0>0$, with $r_0<1<R_0$, satisfying \eqref{rR} and let $0<r\le\min\{e^{-1},r_0\}$ and $R\ge\max\{e,R_0\}$. These parameters will be fixed later. 
For every $u\in C^\infty_c(\Omega)$, let $(v^0,v,v^\infty)$ be the triple of functions defined as in Lemma \ref{L:splitting} and set
\[
T_0=\{r^2<|x|<r\}\,,\qquad T_\infty=\{R<|x|<R^2\}\,,\qquad \ell=\min\{|\log r|,\log R\}\,.
\]
By \eqref{+++1} and \eqref{eq:remainder-estimate},
\begin{equation}\label{estim-A}
\mathcal R(u)\ge\mathcal R(v^0)+\mathcal R(v)+\mathcal R(v^\infty)- \frac{C}{\ell^2}\int_{T}\left[|x|^{-2}|\nabla u|^2+|x|^{-4}u^2\right]dx
\end{equation}
where $T=(T_0\cup T_\infty)\cap\Omega$ and $C$ is a constant depending only on $d$.
Since $|x|\ge r^2$ on $\mathrm{supp}(v)$ and $|v|\le |u|$, 
\begin{equation}\label{estim-AA}
\mathcal R(v)\ge\int_{\Omega}(\Delta v)^2\,dx-\mu_0(\mathcal C) r^{-8}\int_\Omega u^2\,dx\,.
\end{equation}
Let us estimate the integral in \eqref{estim-A}. To this aim, the following identity is useful:
\[
\varphi_0\,\nabla v^0+
\varphi\,\nabla v+
\varphi_\infty\,\nabla v^\infty=u\underbrace{\left(\varphi_0\,\nabla\varphi_0+\varphi\,\nabla\varphi+\varphi_\infty\,\nabla\varphi_\infty\right)}_{=0}+\underbrace{\left(\varphi_0^2+\varphi^2+\varphi_\infty^2\right)}_{=1}\nabla u=\nabla u\,.
\]
Then, by the Cauchy-Schwarz inequality,
\[
\left|\nabla u\right|^2\le\left|\nabla v^0\right|^2+\left|\nabla v\right|^2+\left|\nabla v^\infty\right|^2
\]
and thus
\begin{equation}\label{estim-B}
\int\limits_{T}|x|^{-2}\left|\nabla u\right|^2dx\le \int\limits_{T_0\cap\Omega}|x|^{-2}\left|\nabla v^0\right|^2dx+\int\limits_{T}|x|^{-2}\left|\nabla v\right|^2dx+\int\limits_{T_\infty\cap\Omega}|x|^{-2}\left|\nabla v^\infty\right|^2dx
\end{equation}
since $v^0|_{T_\infty}=0$ and $v^\infty|_{T_0}=0$. We apply \eqref{eq:localgrad} to $v^0$, with $r_1=r^2$ and $r_2=r$, and to $v^\infty$, with $r_1=R$ and $r_2=R^2$, obtaining that
\begin{gather*}
\int\limits_{T_0\cap\Omega}|x|^{-2}\left|\nabla v^0\right|^2dx\le\mathcal R(v^0)+C_1\int\limits_{T_0\cap\Omega}|x|^{-4}(v^0)^2\,dx\le \mathcal R(v^0)+C_1r^{-8}\int\limits_{T_0\cap\Omega}u^2\,dx
\\
\int\limits_{T_\infty\cap\Omega}|x|^{-2}\left|\nabla v^\infty\right|^2dx\le\mathcal R(v^\infty)+C_1\int\limits_{T_\infty\cap\Omega}|x|^{-4}(v^\infty)^2\,dx\le \mathcal R(v^\infty)+C_1r^{-8}\int\limits_{T_\infty\cap\Omega}u^2\,dx\,.
\end{gather*}
As far as the middle term in the right hand side of \eqref{estim-B} is concerned, we use the elementary inequality $ab\le\frac{\delta}2 a^2+\frac{1}{2\delta} b^2$ ($\delta>0$). More precisely, we find that, for $\delta>0$ to be fixed later,
\[\begin{split}
\int_{T}|x|^{-2}\left|\nabla v\right|^2dx&\le r^{-4}\int_{T}\left|\nabla v\right|^2dx
\le r^{-4}\int_\Omega\left|\nabla v\right|^2dx=-r^{-4}\int_\Omega v\,\Delta v\,dx\\
&\le r^{-4}\left\|v\right\|_{L^2(\Omega)}\left\|\Delta v\right\|_{L^2(\Omega)}\le \frac{r^{-4}\delta}{2}\int_\Omega(\Delta v)^2\,dx+\frac{r^{-4}}{2\delta}\int_\Omega u^2\,dx\,.
\end{split}\]

Hence, from \eqref{estim-B} it follows that
\begin{equation}\label{estim-C}
\int_{T}|x|^{-2}\left|\nabla u\right|^2dx\le 
\mathcal R(v^0)+
\mathcal R(v^\infty)+
\frac{r^{-4}\delta}{2}\int_\Omega(\Delta v)^2\,dx+
\left(C_1r^{-8}+\frac{r^{-4}}{2\delta}\right)\int_\Omega u^2\,dx
\end{equation}
Plugging \eqref{estim-AA} and \eqref{estim-C} in \eqref{estim-A} and since
\[
\int_T|x|^{-4}u^2\,dx\le r^{-8}\int_\Omega u^2\,dx
\]
we arrive at
\begin{align}
\mathcal R(u)&\ge \mathcal R(v^0)+\mathcal R(v^\infty)+
\int_{\Omega}(\Delta v)^2\,dx-\mu_0(\mathcal C)r^{-8}\int_\Omega u^2\,dx
\nonumber
\\
&\quad-\frac{C}{\ell^2}\left[\mathcal R(v^0)+
\mathcal R(v^\infty)+
\frac{r^{-4}\delta}{2}\int_\Omega(\Delta v)^2\,dx+
\left(C_1r^{-8}+\frac{r^{-4}}{2\delta}\right)\int_\Omega u^2\,dx\right]
-\frac{C}{\ell^2}\,r^{-8}\int_\Omega u^2\,dx
\nonumber
\\
&=\left(1-\frac{C}{\ell^2}\right)\left[\mathcal R(v^0)+
\mathcal R(v^\infty)\right]+\left(1-\frac{Cr^{-4}\delta}{2\ell^2}\right)\int_{\Omega}(\Delta v)^2\,dx
\nonumber
\\
&\quad-\left[\mu_0(\mathcal C)r^{-8}+\frac{C}{\ell^2}\left(C_1r^{-8}+\frac{r^{-4}}{2\delta}\right)\right]\int_\Omega u^2\,dx\,.
\label{estim-D}
\end{align}
Now, recalling that $C$ is a positive constant depending only on the dimension $d$ and that $C_1$ depends only on $d$ and $\mu_0(\mathcal C)$, we set
\[
\ell_0=\max\{1,C^{1/2}\}
\]
and we take
\[
r=\min\{r_0,e^{-\ell_0}\}\,,\qquad R=\max\{R_0,e^{\ell_0}\}\,,\qquad
\delta=\frac{2\ell^2r^4}{C}\,.
\]
Thus, in particular, $r\le e^{-1}$ and $R\ge e$, as required at the beginning.  
Since $\ell=\min\{|\log r|,\log R\}$, we have $\ell\ge\ell_0$. 
Moreover, for $v^0,v^\infty\in C^\infty_c(\mathcal C)$, it holds that $\mathcal R(v^0)\ge 0$ and $\mathcal R(v^\infty)\ge 0$. Thus \eqref{estim-D} implies that
\[
\mathcal R(u)\ge
-r^{-8}\left[\mu_0(\mathcal C)+\frac{\ell_0^2}{\ell^2}\left(C_1+\frac{\ell_0^2}{4\ell^2}\right)\right]\int_\Omega u^2\,dx\,.
\]
Since $r\ge e^{-\ell_0}\ge r_0e^{-\ell_0}$ (because $r_0<1$), we showed that there exists a constant  $C_0>0$ such that
\[
\mathcal R(u)\ge - r_0^{-8}C_0\int_\Omega u^2\,dx\quad\forall u\in C^\infty_c(\Omega)\,.
\]
Consequently, $\mu_\lambda(\Omega)=\mu_0(\mathcal C)$ for every $\lambda\le -r_0^{-8}C_0$. The theorem is completely proved.
\QED
\begin{Remark}\label{R:lambda*}
According to the previous proof, if $\Omega$ is a bulging cone with underlying cone $\mathcal C$ and $\Omega\cap B_{r_0}=\mathcal C\cap B_{r_0}$, then $\lambda_\Omega^*\ge-r_0^{-8}C_0$ where $C_0$ is a positive constant  depending only on $\mu_0(\mathcal C)$ and on the dimension $d$.  
\end{Remark}


\begin{thebibliography}{XX}
\footnotesize


\bibitem{BEL2015}
A.~A. Balinsky, W.~D. Evans, R.~T. Lewis: {\it The Analysis and Geometry of Hardy's Inequality}, Universitext, Springer, 2015


\bibitem{BFT2018}
G. Barbatis, S. Filippas, A. Tertikas: Sharp Hardy and Hardy-Sobolev inequalities with point singularities on the boundary, J. Math. Pures Appl. (9) {\bf 117} (2018), 146--184

\bibitem{B1989}
D.~M. Bennett: An extension of Rellich's inequality, Proc. Amer. Math. Soc. {\bf 106} (1989), no.~4, 987--993

\bibitem{BC2025}
E. Berchio, P. Caldiroli: Weighted Hardy-Rellich inequalities via the Emden-Fowler transform, arXiv 2504.09306 (2025)

\bibitem{BM1997}
H. Brezis, M. Marcus: Hardy's inequalities revisited, Ann. Scuola Norm. Sup. Pisa, Classe di Scienze $4^{\text{a}}$ serie \textbf{25} (1997), 217--237

\bibitem{CM2012} P. Caldiroli, R. Musina: Rellich inequalities with weights, Calc. Var. \textbf{45} (2012), 147--164

\bibitem{CM2026} P. Caldiroli, R. Musina: Rellich-Poincar\'e inequalities and improved Rellich inequalities, preprint arXiv:2611.05343 (2026)

\bibitem{FM2012}
M. M. Fall, R. Musina: Hardy-Poincar\'e inequalities with boundary singularities, Proc. Roy. Soc. Edinburgh Sect. A \textbf{142} (2012), 769--786

\bibitem{F2012CCM} 
M. M. Fall: On the Hardy-Poincar\'e inequality with boundary singularities, Commun. Contemp. Math. \textbf{14}, no.~3, 1250019 (2012)

\bibitem{F2012NA} 
M. M. Fall: A note on Hardy's inequalities with boundary singularities, Nonlin. Anal. TMA \textbf{75} (2012), 951--963

\bibitem{KMR2001}
V.~A. Kozlov, V.~G. Maz'ya and J. Rossmann, {\it Spectral problems associated with corner singularities of solutions to elliptic equations}, Mathematical Surveys and Monographs, 85, Amer. Math. Soc., Providence, RI, 2001

\bibitem{M2000}
E. Mitidieri: A simple approach to Hardy inequalities, Math. Notes \textbf{67} (2000), 479--486

\bibitem{M2026}
E. Mitidieri: The critical Rellich threshold and the sign of the clamped plate, DOI: 10.13140/RG.2.2.18839.20645, preprint (2026)

\bibitem{PT2005}
Y. Pinchover, K. Tintarev: Existence of minimizers for Schr\"odinger operators under domain perturbations with application to Hardy's inequality, Indiana Univ. Math. J. {\bf 54} (2005), no.~4, 1061--1074

\bibitem{R1956}
F. Rellich: Halbbeschr\"ankte Differentialoperatoren h\"oherer Ordnung. In: Gerretsen, J.C.H., de Groot, J. (eds.) Proceedings of the International Congress of Mathematicians (1954), vol. III, pp. 243--250. Noordhoff, Groningen (1956)

\bibitem{Y1999}
D.~R. Yafaev: Sharp constants in the Hardy-Rellich inequalities, J. Funct. Anal. {\bf 168} (1999), no.~1, 121--144

\end{thebibliography}
\end{document}